\documentclass[11pt]{amsart}
\usepackage{needspace}
\usepackage{amsmath,amssymb,amsthm}
\usepackage[margin=1in]{geometry}
\usepackage[hidelinks]{hyperref}
\usepackage{pgfplots}
\pgfplotsset{compat=1.18}
\hypersetup{pdftitle={Unit arcs with prescribed chord: a one-parameter refinement of Moser's worm problem},pdfauthor={Damiano Ognissanti}}
\newtheorem{theorem}{Theorem}[section]
\newtheorem{proposition}[theorem]{Proposition}
\newtheorem{lemma}[theorem]{Lemma}
\newtheorem{corollary}[theorem]{Corollary}
\theoremstyle{definition}
\newtheorem{definition}[theorem]{Definition}
\newtheorem{question}[theorem]{Question}
\DeclareMathOperator{\area}{area}
\newcommand{\W}{\mathcal{W}}

\title[Unit arcs with prescribed chord]{Unit arcs with prescribed chord:\\ a one-parameter refinement of Moser's worm problem}

\author{Damiano Ognissanti}
\address{Department of Mathematical Sciences\\
Chalmers University of Technology and University of Gothenburg, Sweden}
\email{damiano@chalmers.se}
\date{}

\begin{document}

\begin{abstract}
Moser's worm problem asks for the smallest area $\alpha$ of a convex set containing a
congruent copy of every curve of length one that may cross itself (a worm).
We split the family of worms according to their chords $t\in[0,1]$, the distance between their endpoints, and
introduce the function $H(t)$, defined as the infimum of the areas of convex sets containing a
congruent copy of every worm with chord $t$. 
The function $H$ connects the problem for closed worms ($t=0$) and the trivial case $t=1$, where the worm is a line segment.
We prove that $H$ has a maximum, and denote by $D$ the smallest maximiser.
The main result of the paper is that $H(D) > H(0)$, so closed worms are not the hardest to cover.
We also prove that $0.1913 \le D \le 0.9793$.
\end{abstract}

\maketitle
\begin{center}
\emph{To Henrietta.}
\end{center}
\vspace{0.69em}

\section{Introduction}
A \emph{worm} is a curve $\gamma\colon[0,1]\to\mathbb{R}^2$ of length one that may cross itself.
A congruent copy of a worm is a worm that has been transformed by a function that preserves distances (rotations, translations, reflections, and their combinations). 
A set that contains a congruent copy of each worm in a family of worms is said to cover that family.
Moser's worm problem asks for the smallest area $\alpha$ of a convex set that covers the family of all worms~\cite{We03}, \cite[Problem~D18]{CFG}. Not all authors allow reflections when defining the problem, so for each quoted result below we state which convention was used. 

Moser's worm problem is still open, but the best bounds we are aware of for the area are $\alpha\in[0.239,0.24633\ldots]$ announced by Keller~\cite{Keller} in a recent preprint. Keller allows reflections. The best published upper bound is $\alpha\le\pi/12$~\cite{PW}, also allowing reflections.

The distance between the endpoints of the worm $|\gamma(0)-\gamma(1)|$ is called the \emph{chord} of the worm, and if the chord equals $0$ (i.e., $\gamma(0)=\gamma(1)$) the worm is called closed.
Let $\kappa$ be the smallest area of a convex set that covers the family of all closed worms. The lower bound $0.1\le\kappa$ was proven by Grechuk and Som-am~\cite{GS}. The authors do not allow reflections, but the test curves used (circle, line segment, rectangle) are symmetric under reflections, so the bound holds with the convention used in this paper.

F\"uredi and Wetzel~\cite{FW} studied the smallest area of a convex set covering closed curves of length two and found an upper bound of $0.448504$, which gives $\kappa\le 0.11213$ when scaling down the length of the curve by a factor of $2$ (and the area by a factor of $4$). Since reflections only make the family easier to cover, this bound can be used regardless of convention.
Wichiramala found a cover for closed worms with area under $0.11023$~\cite{Wi}. However, Wichiramala's proof relies on numerical computations, so we use the F\"uredi and Wetzel bound, which has an analytic proof.

This paper groups all worms with the same chord $t$ into a family $\W_t$ and studies the least area of a convex set that covers each of these families by defining:

\begin{definition}
For $t\in[0,1]$ let $\W_t$ be the family of worms with chord $t$, and let
\[
H(t)=\inf\{\area(K): K\subset\mathbb{R}^2 \text{ convex and covers } \W_t\}.
\]
\end{definition}

It is clear from the definition that $H(0)=\kappa$, and $H(1)=0$ (since a worm with chord $1$ is a line segment). Similarly, $H(t)\le\alpha$, since every convex set that covers all worms must also cover $\W_t$ for any $t$. The function $H$ thus connects the problem for closed worms and the trivial case. It also splits Moser's problem by chords, which gives rise to the natural question: which chord is the \emph{hardest} to cover, i.e., what is the maximiser of $H$? 

The chord has been used before by Maki, Wetzel and Wichiramala~\cite{MWW}, where they show that worms with chord $t\le\frac{\pi-2}{\pi+2}$ lie in the convex hull of a convex arc of the same length, but, as far as we are aware, the function $H$ has never been studied.

\subsection*{Main results}
Section~\ref{sec:basic} gives:
\begin{itemize} 
    \item An upper bound from an ellipse (Proposition~\ref{prop:ellipse}).
    \item Lower bounds from a semicircle (Proposition~\ref{prop:semicircle}) and a triangle (Proposition~\ref{prop:triangle}). 
    \item That $H$ is asymptotically like $\sqrt{1-t}$ close to $t=1$ (Corollary~\ref{cor:near1}).
\end{itemize}
Section~\ref{sec:comparison} compares $H(s)$ with $H(t)$, shows that $H$ is continuous (Corollary~\ref{cor:cont}), and defines $D$, the smallest $t$ where $H$ attains its maximum (Definition~\ref{def:D}).
Section~\ref{sec:max} contains the main result of the paper, Theorem~\ref{thm:D}: $H(D) > \kappa = H(0)$, so closed worms are not the hardest to cover. Moreover, we show that $0.1913 \le D \le 0.9793$ (see Figure~\ref{fig:bounds}).
Finally, Section~\ref{sec:open} lists open problems.

\section{Elementary bounds}\label{sec:basic}
Before trying to find where $H$ attains its largest values, we must know approximately how large $H$ is. This section finds an upper bound from an ellipse (that works for \emph{all} worms with chord $t$), and lower bounds from a semicircular worm and a V-shaped worm. The two ideas behind the lower bounds are that each set that covers $\W_t$ must contain a copy of such a worm, and that a convex set containing a worm also contains its convex hull, i.e., the semidisc or the triangle.

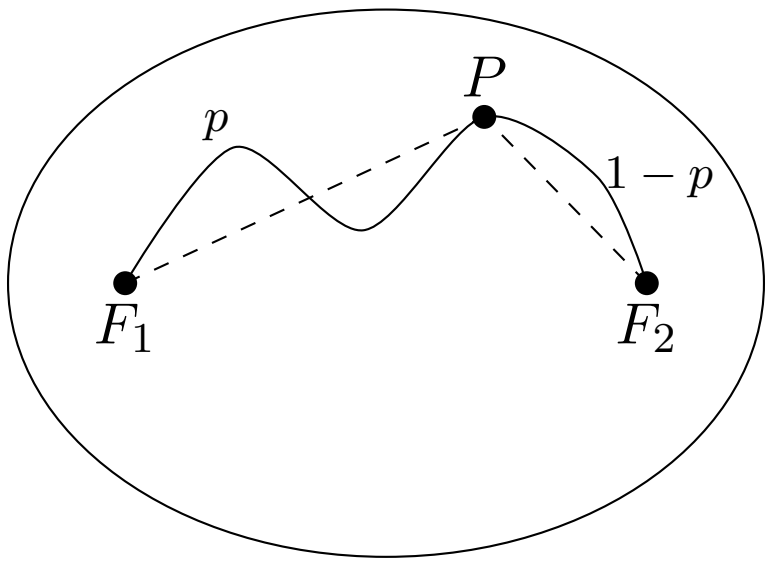
\begin{figure}[ht]
\centering
\begin{tikzpicture}[scale=5]
\draw (0,0) ellipse (0.5 and 0.362);
\draw plot[smooth] coordinates {(-0.345,0) (-0.2,0.18) (-0.03,0.07) (0.13,0.22) (0.28,0.14) (0.345,0)};
\draw[dashed] (-0.345,0) -- (0.13,0.22);
\draw[dashed] (0.345,0) -- (0.13,0.22);
\fill (-0.345,0) circle (0.45pt);
\node[below] at (-0.345,0) {$F_1$};
\fill (0.13,0.22) circle (0.45pt);
\node[above] at (0.13,0.22) {$P$};
\fill (0.345,0) circle (0.45pt);
\node[below] at (0.345,0) {$F_2$};
\node[above left, inner sep=1pt, font=\footnotesize] at (-0.2,0.18) {$p$};
\node[right, inner sep=1pt, font=\footnotesize] at (0.28,0.14) {$1-p$};
\end{tikzpicture}
\caption{Illustration of the proof of Proposition~\ref{prop:ellipse}.}
\label{fig:ellipse}
\end{figure}

\begin{proposition}\label{prop:ellipse}
For $t\in[0,1]$,
\[
H(t)\le \frac{\pi}{4}\sqrt{1-t^2}.
\]
\end{proposition}

\begin{proof}
Let $\gamma$ be a worm in $\W_t$ with endpoints $\gamma(0)$ and $\gamma(1)$.
This worm can be rotated to make the line segment joining the endpoints horizontal. Since the chord is $t$, the worm can be moved so that the endpoints end up at $F_{1}=(-t/2,0)$ and $F_{2}=(t/2,0)$.
Let $P$ be a point on the curve and let the length of the sub-arc from $F_{1}$ to $P$ be $p$. 
The sub-arc from $P$ to $F_{2}$ is then of length $1-p$ (see Figure~\ref{fig:ellipse}).
Since the straight path is the shortest: 
$\lvert PF_{1}\rvert+\lvert PF_{2}\rvert\le p+(1-p)=1$.
This shows that $\gamma$ lies inside an ellipse with foci $F_1, F_2$ and semi-major axis $a=1/2$. Since the distance from the centre to each focus is $t/2$, the semi-minor axis is $b=\sqrt{\frac{1}{4}-\frac{t^2}{4}}=\sqrt{1-t^2}/2$, so the ellipse has area $\frac{\pi}{4}\sqrt{1-t^2}$.
This elliptical disc depends only on $t$ and is convex. 
The argument works for any $\gamma\in\W_t$, so a copy of every worm in $\W_t$ is contained in the elliptical disc. It thus covers $\W_t$, and by definition
$H(t)\le\frac{\pi}{4}\sqrt{1-t^2}$.
\end{proof}

\begin{figure}[ht]
\centering
\begin{tikzpicture}[scale=3]
  \draw[very thick] (0:1) arc (0:180:1);
  \draw (-1,0) -- (1,0);
  \draw (30:1) -- (150:1);
  \fill (150:1) circle (0.6pt);
  \node[above left] at  (150:1) {$Q_1$};
  \fill (30:1) circle (0.6pt);
  \node[above right] at (30:1) {$Q_2$};
  \node[above] at (90:1) {$\gamma$};
  \draw[dashed] (0,0) -- (0,0.5);
  \node[right] at (0,0.25) {$y$};
\end{tikzpicture}
\caption{Illustration of the proof of Proposition~\ref{prop:semicircle}.}
\label{fig:semicircle}
\end{figure}
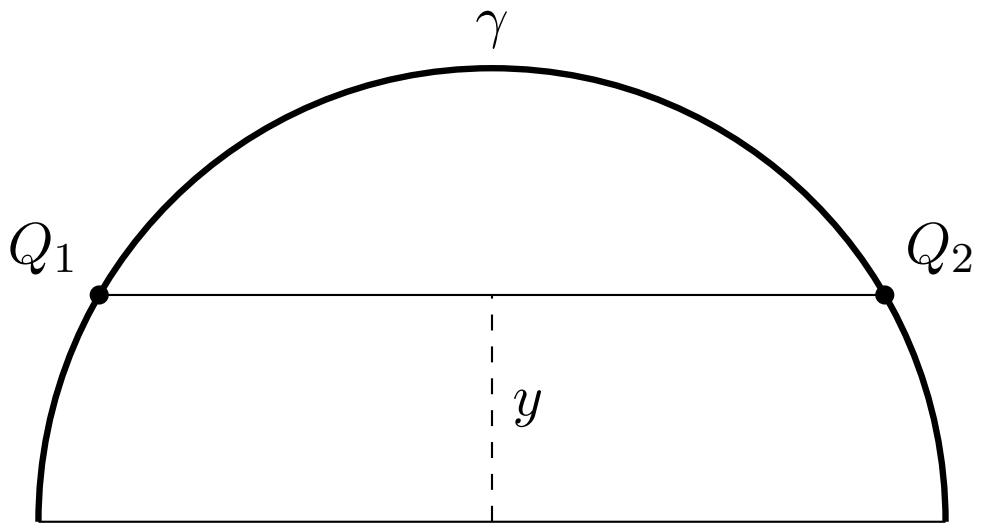

\needspace{4\baselineskip}
\begin{proposition}\label{prop:semicircle}
$H(2/\pi)\ge 1/(2\pi)\approx0.15915$.
\end{proposition}

\begin{proof}
Let $\gamma$ be a worm that forms a semicircle with centre at $(0,0)$ and with the arc above the $x$-axis. Since the worm has length $1$, this semicircle has radius $r=1/\pi$. The chord is the diameter $2r=2/\pi$, so $\gamma\in\W_{2/\pi}$.  
Take an arbitrary convex set $K$ that covers $\W_{2/\pi}$. Then $K$ contains a worm that is congruent to $\gamma$. Now move $K$ so that the copy coincides with $\gamma$. This is permitted since neither area nor convexity changes when $K$ is moved.
The semicircular disc bounded by $\gamma$ and the diameter has area $1/(2\pi)$.
For $0 \le y \le r$ let $Q_1=(-\sqrt{r^2-y^2},y)$ and $Q_2=(\sqrt{r^2-y^2},y)$ be two points on the semicircle with the same $y$-coordinate (see Figure~\ref{fig:semicircle}).
These points are on $\gamma$ and thus inside the moved $K$. Draw a line segment between the points. Since $K$ is convex, it contains all points on the line segment in the semicircular disc at height $y$. Since this holds for every such $y$, all points in the semicircular disc are contained in $K$.
For each such $K$ we have that $\area(K)\ge 1/(2\pi)$ and thus $H(2/\pi)\ge 1/(2\pi)$ since $H$ is an infimum.
\end{proof}

\begin{figure}[ht]
\centering
\begin{tikzpicture}[scale=5]
\draw[very thick] (-0.345,0) -- (0,0.362);
\draw[very thick] (0.345,0) -- (0,0.362);
\draw  (-0.345,0) -- (0.345,0);
\draw[dashed]  (0,0) -- (0,0.2);
\node[right] at (0,0.1) {$y$};
\draw (-0.154,0.2) -- (0.154,0.2);
\fill (-0.154,0.2) circle (0.45pt);
\node[above left] at (-0.154,0.2) {$Q_1$};
\fill (0.154,0.2) circle (0.45pt);
\node[above right] at (0.154,0.2) {$Q_2$};
\node[above] at (0,0.362) {$\gamma$};
\end{tikzpicture}
\caption{Illustration of the proof of Proposition~\ref{prop:triangle}.}
\label{fig:triangle}
\end{figure}
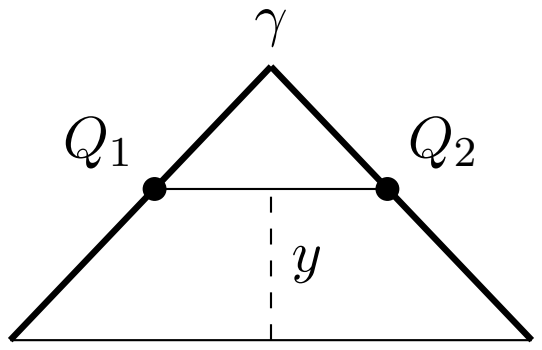

\begin{proposition}\label{prop:triangle}
For $t\in[0,1]$, $H(t)\ge t\sqrt{1-t^2}/4$.
\end{proposition}

\begin{proof}
Let $\gamma$ be a worm consisting of two segments of length $1/2$ forming the legs of a triangle, with endpoints at $(-t/2,0)$ and $(t/2,0)$. The Pythagorean theorem gives that the tip is at $(0, \sqrt{1-t^2}/2)$. The endpoints are at distance $t$, so $\gamma\in\W_t$.
Take an arbitrary convex set $K$ that covers $\W_{t}$. Then $K$ contains a worm that is congruent to $\gamma$. Now move $K$ so that the copy coincides with $\gamma$. This is permitted since neither area nor convexity changes when $K$ is moved.
The triangle is bounded by $\gamma$ and the segment joining its endpoints, and has area $t\sqrt{1-t^2}/4$.
For $0\le y\le\sqrt{1-t^2}/2$ let $Q_1$ and $Q_2$ be points on the legs with the same $y$-coordinate (see Figure~\ref{fig:triangle}).
These points are on $\gamma$ and thus inside the moved $K$. Draw a line segment between the points. Since $K$ is convex, it contains all points on the line segment in the triangle at height $y$. Since this holds for every such $y$, all points in the triangle are contained in $K$.
For each such $K$ we have that $\area(K)\ge t\sqrt{1-t^2}/4$ and thus $H(t)\ge t\sqrt{1-t^2}/4$ since $H$ is an infimum.
\end{proof}

\needspace{4\baselineskip}
\begin{corollary}\label{cor:near1}
For $t\in(0,1)$, $t\sqrt{1-t^2}/4 \le H(t) \le\frac{\pi}{4}\sqrt{1-t^2}$.
Moreover $H(t)\asymp\sqrt{1-t}$ as $t\to 1$ and $H(t)\to0=H(1)$.
\end{corollary}

\begin{proof}
From Propositions~\ref{prop:ellipse} and~\ref{prop:triangle}, we have that 
\[t\sqrt{1-t^2}/4 \le H(t) \le\frac{\pi}{4}\sqrt{1-t^2},\quad\text{i.e.,}\]
\[t\sqrt{1+t}/4\le\frac{H(t)}{\sqrt{1-t}}\le\frac{\pi}{4}\sqrt{1+t}.\]
Both bounds grow when $t$ grows, so if we study the interval $[1/2,1)$ we can let $t=1/2$ on the left-hand side and $t=1$ on the right-hand side to see that for all $t\in[1/2,1)$
    \[(1/2)\cdot\sqrt{3/2}/4 \le \frac{H(t)}{\sqrt{1-t}} \le \pi\sqrt{2}/4,\] 
so as $t\to 1$, $H(t) \asymp \sqrt{1-t}$ (the quotient is bounded above and below).
We have that $0\le H(t) \le \frac{\pi}{4}\sqrt{1-t^2}$, so when $t\to1$, $H(t)\to 0 = H(1)$, which shows $H(t)$ is continuous at $t=1$.
\end{proof}

\section{The comparison theorem}\label{sec:comparison}
The bounds in Section~\ref{sec:basic} only concern one $t$ at a time.
To compare $H(s)$ and $H(t)$ we first need to find a way to go between different chords.
The idea is to take a worm with chord $t$, shrink it by a factor $\lambda$, and add a straight tail so that it again has length $1$ and chord exactly $s$.
Each worm $\gamma$ in $\W_t$ gives a constructed worm in $\W_s$ containing the shrunken copy $\lambda\gamma$.
Therefore each set that covers $\W_s$ contains a copy of $\lambda\gamma$ for each $\gamma\in\W_t$. Scaling such a set up by $1/\lambda$ gives a cover of $\W_t$.
The area is multiplied by $1/\lambda^2$, which gives Theorem~\ref{thm:comparison}.

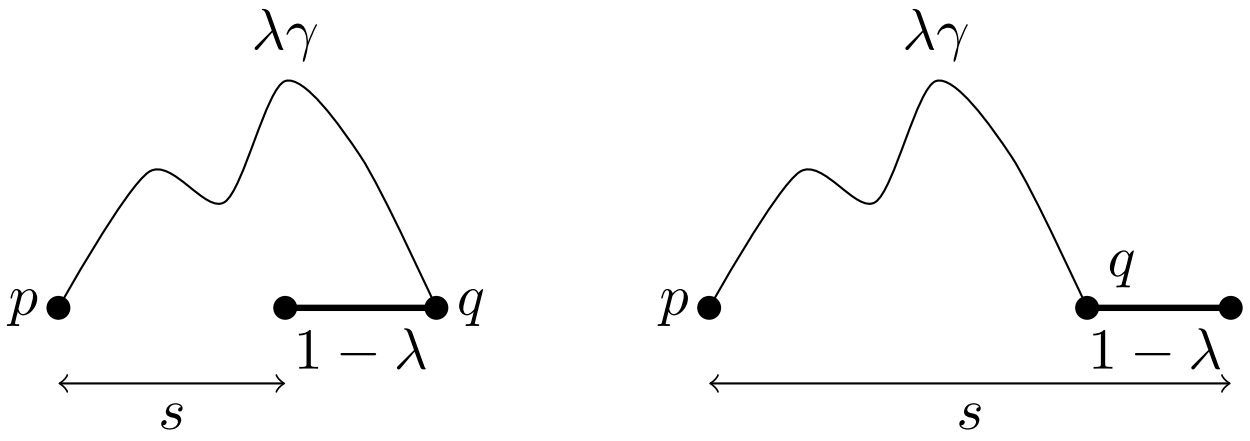
\begin{figure}[ht]
\centering
\begin{tikzpicture}[scale=5]
    \draw plot[smooth] coordinates {(0,0) (0.12,0.18) (0.22,0.14) (0.3,0.3) (0.4,0.2) (0.5,0)};
\draw[very thick] (0.5,0) -- (0.3,0);

\fill (0,0) circle (0.45pt);
\node[left] at (0,0) {$p$};
\fill (0.5,0) circle (0.45pt);
\node[right] at (0.5,0) {$q$};
\fill (0.3,0) circle (0.45pt);

\node[above] at (0.3,0.3) {$\lambda\gamma$};
\node[below] at (0.4,0) {$1-\lambda$};

\draw[<->] (0,-0.1) -- (0.3,-0.1);
\node[below] at (0.15,-0.1) {$s$};
\end{tikzpicture}
\qquad
\begin{tikzpicture}[scale=5]
\draw plot[smooth] coordinates {(0,0) (0.12,0.18) (0.22,0.14) (0.3,0.3) (0.4,0.2) (0.5,0)};
\draw[very thick] (0.5,0) -- (0.69,0);

\fill (0,0) circle (0.45pt);
\node[left] at (0,0) {$p$};
\fill (0.5,0) circle (0.45pt);
\node[above right] at (0.5,0) {$q$};
\fill (0.69,0) circle (0.45pt);

\node[above] at (0.3,0.3) {$\lambda\gamma$};
\node[below] at (0.59,0) {$1-\lambda$};

\draw[<->] (0,-0.1) -- (0.69,-0.1);
\node[below] at (0.345,-0.1) {$s$};
\end{tikzpicture}
\caption{Illustration of the proof of Lemma~\ref{lem:tail}.}
\label{fig:tail}
\end{figure}

\begin{lemma}[Tail lemma]\label{lem:tail}
Let $0\le t,s\le 1$ with $s\ne t$, $t<1$, and put
\[
\lambda=\begin{cases}\dfrac{1+s}{1+t}, & s<t,\\[2ex] \dfrac{1-s}{1-t}, & s>t.\end{cases}
\]
Then for every $\gamma\in\W_t$ there is $\eta\in\W_s$ containing $\lambda\gamma$.
\end{lemma}

\begin{proof}
We start by proving that $\lambda\in[0,1)$ both when $s<t$ and when $s>t$. 
If $s<t$, then $1+t>1+s$ since $t>s$, and $1+t>0$. Hence the denominator
is positive and larger than the numerator, so $\lambda<1$, and
$\lambda\ge0$ since the numerator is positive.
If $s>t$, then $1-t>1-s$ since $s>t$, and $1-t>0$ since $t<1$. Hence the
denominator is positive and larger than the numerator, so $\lambda<1$, and
$\lambda\ge0$ since $1-s\ge0$.
Take an arbitrary worm $\gamma\in\W_t$ and scale it to $\lambda\gamma$. Let $p$ and $q$ be the endpoints of $\lambda\gamma$.
The chord of $\lambda\gamma$ is now $\lambda t$ and the length of the scaled arc is $\lambda$.
Following the line through $p$ and $q$, add a tail of length $1-\lambda$ from $q$, towards $p$ if $s<t$ and away from $p$ if $s>t$ (if $p=q$ the direction does not matter). Call this new arc $\eta$. Since $\eta$ has length $\lambda + (1-\lambda) = 1$, it is a worm (see Figure~\ref{fig:tail}).
The distance between $p$ and the end of the tail, i.e., the chord of $\eta$, is $s$, since if $s<t$ we have that $\lambda t-(1-\lambda)=\lambda(1+t)-1=s$ (and $s\ge 0$ so it does not pass $p$), and if $s>t$ we have $\lambda t + (1-\lambda)=1-\lambda(1-t)=s$.
So $\eta\in\W_s$ and $\eta$ contains $\lambda\gamma$.
\end{proof}

\begin{theorem}[Comparison theorem]\label{thm:comparison}
For $0\le s\le t<1$,
\[
\Bigl(\frac{1-t}{1-s}\Bigr)^{2} H(s)\;\le\; H(t)\;\le\;\Bigl(\frac{1+t}{1+s}\Bigr)^{2} H(s).
\]
\end{theorem}

\begin{proof}
The case $s=t$ is trivial.
We first show that $H(t)\le H(s)/\lambda^2$ for all distinct $s,t\in[0,1)$, where $\lambda$ is as in Lemma~\ref{lem:tail}.
Note that $\lambda>0$ since $s,t<1$.
Let $K$ be a convex set that covers $\W_s$.
Take an arbitrary worm $\gamma\in\W_t$.
By Lemma~\ref{lem:tail} there exists a worm $\eta\in\W_s$ containing $\lambda\gamma$.
Then $K$ contains a copy of $\eta$, and thus a copy of $\lambda\gamma$.

If $K$ is scaled up by $1/\lambda$, the larger convex set contains a copy of $\gamma$.
Since the lengths were scaled by $1/\lambda$, the new set has area $\area(K)/\lambda^2$.
As $\gamma$ was arbitrary, the new set covers the entire $\W_t$ and is convex, so $H(t)\le\area(K)/\lambda^2$, and we have that $\lambda^2H(t) \le \area(K)$. 
A lower bound for all areas is $\lambda^2 H(t)$, and $H(s)$ is the largest lower bound,
so we get $\lambda^2H(t)\le H(s)$, which gives $H(t) \le H(s)/\lambda^2$.

For $s < t$ we have $\lambda = (1+s)/(1+t)$, which gives $H(t) \le ((1+t)/(1+s))^2 H(s)$.
Exchanging the roles of $s$ and $t$ we instead have $\lambda = (1-t)/(1-s)$ and $H(s) \le ((1-s)/(1-t))^2 H(t)$, which gives $((1-t)/(1-s))^2 H(s) \le H(t)$.
\end{proof}

Using the comparison theorem, we show that $H$ cannot change too fast when $t$ changes, which means $H$ is continuous on $[0,1]$. Hence $H$ has a largest value, and $D$ exists.
With $s=0$ we also compare $H$ with $\kappa$ and find that it lies between two multiples of $\kappa$. 
\begin{corollary}\label{cor:cont}
$H$ is continuous on $[0,1]$, positive on $[0,1)$, and
\[
(1-t)^2\kappa\le H(t)\le(1+t)^2\kappa\qquad(0\le t\le1).
\]
In particular $H$ attains its maximum on $[0,1]$ and there is a smallest point in $[0,1]$ at which the maximum is attained.
\end{corollary}

\begin{proof}
For $t < 1$ the inequality follows from Theorem~\ref{thm:comparison} with $s = 0$, since $H(0) = \kappa$, and at $t = 1$ the inequality gives $0 \le 0 \le 4\kappa$, since $H(1)=0$.

For $0 \le s < t < 1$ Theorem~\ref{thm:comparison} gives
\begin{align*}
H(t)-H(s) &\le \Bigl(\bigl(\tfrac{1+t}{1+s}\bigr)^2-1\Bigr)H(s),\\
H(s)-H(t) &\le \Bigl(1-\bigl(\tfrac{1-t}{1-s}\bigr)^2\Bigr)H(s).
\end{align*}

Proposition~\ref{prop:ellipse} gives that $H(s) \le \frac{\pi}{4}\sqrt{1-s^2} \le \pi/4$ for all $s$, which gives
\begin{align*}
H(t)-H(s) &\le \Bigl(\bigl(\tfrac{1+t}{1+s}\bigr)^2-1\Bigr)\frac{\pi}{4},\\
H(s)-H(t) &\le \Bigl(1-\bigl(\tfrac{1-t}{1-s}\bigr)^2\Bigr)\frac{\pi}{4}.
\end{align*}

Let $x\in[0,1)$. Continuity at $x$ from the left follows by taking $t=x$ and letting $s\to x$, and from the right by taking $s=x$ and letting $t\to x$.
In both cases, when $t-s \to 0$, the quotients go to $1$, hence both right-hand sides go to $0$, so both $H(t)-H(s)\to 0$ and $H(s)-H(t) \to 0$, i.e., $|H(t) - H(s)| \to 0$.
So $H$ is continuous on $[0,1)$. We showed in Corollary~\ref{cor:near1} that $H$ is continuous at $1$, so $H$ is continuous on the closed interval $[0,1]$.

Since $H$ is continuous on the closed interval $[0,1]$, it has a largest value. The set of points where the maximum is attained is closed, since $H$ is continuous, and is non-empty. It therefore has a smallest element. 

Positivity follows from Proposition~\ref{prop:triangle} for $t\in(0,1)$, because $H(t) \ge t\sqrt{1-t^2}/4 > 0$, and $H(0) = \kappa \ge 0.1 > 0$ by Grechuk and Som-am~\cite{GS}.
\end{proof}

\begin{definition}\label{def:D}
    $D$ is the smallest chord $t\in [0, 1]$ where $H$ attains its largest value. By Corollary~\ref{cor:cont}, it is well-defined.
\end{definition}

\section{The location of the maximum}\label{sec:max}
Combining the results of Sections~\ref{sec:basic} and~\ref{sec:comparison}:
\begin{itemize}
  \item At $t=2/\pi$, $H$ is at least $1/(2\pi)$, from Proposition~\ref{prop:semicircle}.
  \item Close to $0$, $H$ is smaller than $1/(2\pi)$, since $H(t) \le (1+t)^2\kappa$ and $\kappa \le 0.11213$.
  \item Close to $1$, $H$ is smaller than $1/(2\pi)$, thanks to Proposition~\ref{prop:ellipse}.
\end{itemize}
The maximiser thus cannot lie close to $0$ or $1$. It must lie in between, and Theorem~\ref{thm:D} gives bounds on where it can lie. 

\begin{theorem}[Location of the maximum]\label{thm:D}
$H(D)\ge 1/(2\pi)>\kappa=H(0)$, and \mbox{$0.1913\le D\le0.9793$}.
\end{theorem}

\begin{figure}[ht]
\centering
\begin{tikzpicture}
\begin{axis}[xmin=0, xmax=1, ymin=0, ymax=0.3, xlabel={$t$}, ylabel={$H(t)$}]
\fill[gray!20] (axis cs:0,0) rectangle (axis cs:0.1913,0.3);
\fill[gray!20] (axis cs:0.9793,0) rectangle (axis cs:1,0.3);
\draw[dotted] (axis cs:0,0.1592) -- (axis cs:1,0.1592);
\addplot[dash dot, domain=0:1, samples=200] {pi/4*sqrt(1-x^2)};
\addplot[densely dotted, domain=0:1, samples=200] {(1-x)^2*0.1};
\addplot[domain=0:1, samples=200] {x*sqrt(1-x^2)/4};
\addplot[dashed, domain=0:1, samples=200] {(1+x)^2*0.11213};
\addplot[only marks] coordinates {(0.6366,0.1592)};
\end{axis}
\end{tikzpicture}
\caption{
Lower bounds from Proposition~\ref{prop:triangle} (solid) and Corollary~\ref{cor:cont} (densely dotted).
Upper bounds from Proposition~\ref{prop:ellipse} (dash-dotted) and Corollary~\ref{cor:cont} (dashed).
The horizontal line (dotted) marks the level $1/(2\pi)$ and the black dot marks $(2/\pi,1/(2\pi))$ from Proposition~\ref{prop:semicircle}.
$D$ cannot lie in the grey areas where $t < 0.1913$ or $t > 0.9793$ (Theorem~\ref{thm:D}).
}
\label{fig:bounds}
\end{figure}
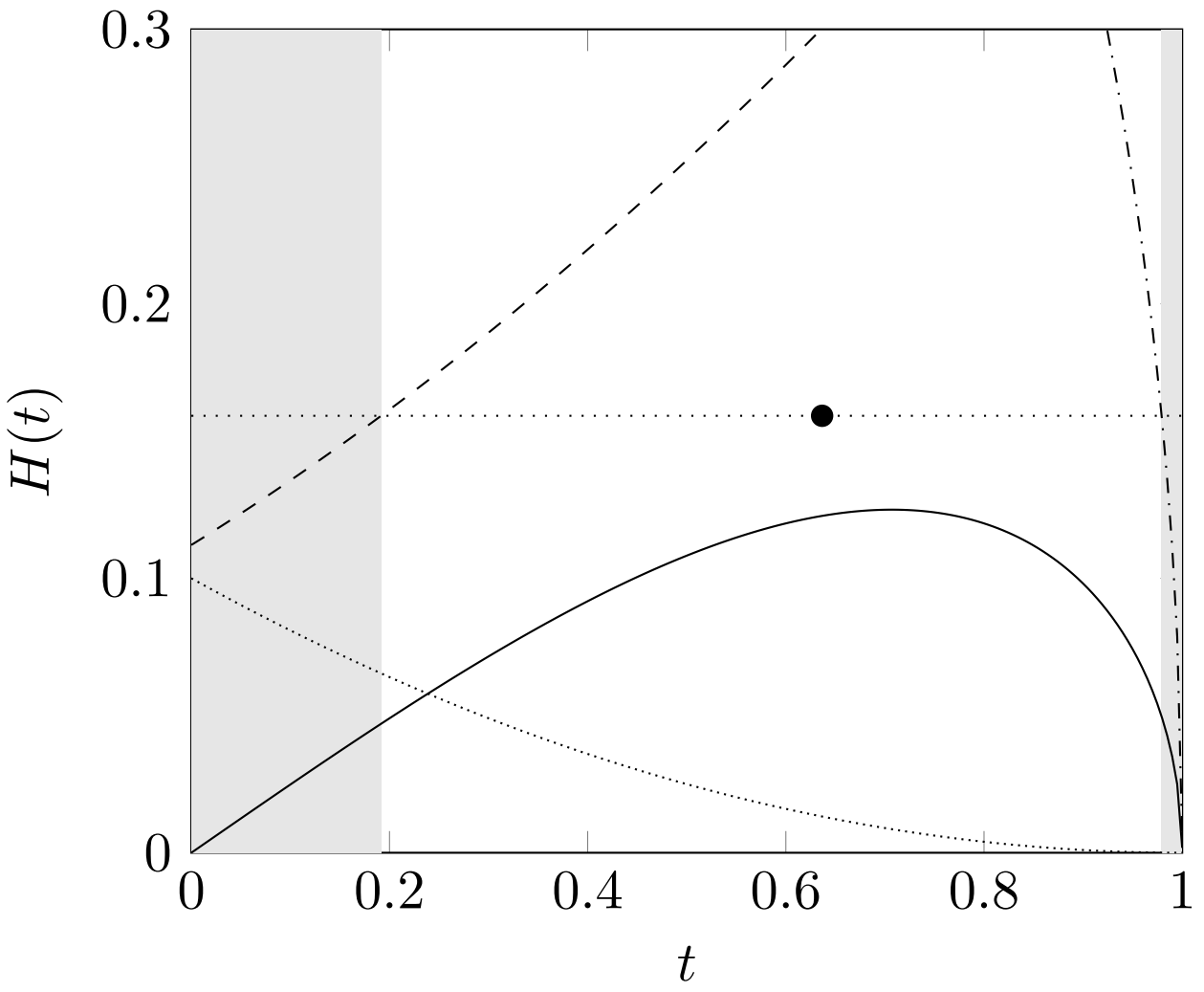

\begin{proof}
By Proposition~\ref{prop:semicircle} we have that
$\max H\ge H(2/\pi)\ge\frac{1}{2\pi}\approx0.15915$.
From~\cite{FW} we know that $\kappa\le 0.11213$,
so $\kappa \le 0.11213 < \frac{1}{2\pi} \le \max H = H(D)$.

Solving $(1+t_0)^2\cdot0.11213 = \frac{1}{2\pi}$ gives 
$t_0=\sqrt{1/(2\pi\cdot0.11213)}-1\approx0.19138$.
If $t<t_0$, Corollary~\ref{cor:cont} gives
\[
H(t)\le(1+t)^2\kappa<(1+t_0)^2\cdot0.11213=\frac{1}{2\pi} \le \max H,
\]
so $t$ is not a point at which the maximum is attained.

Solving $\frac{\pi}{4}\sqrt{1-t_1^2} = 1/(2\pi)$ gives
$t_1=\sqrt{1-4/\pi^4}\approx0.97925$.
If $t>t_1$, Proposition~\ref{prop:ellipse} gives
\[
H(t)\le\frac{\pi}{4}\sqrt{1-t^2}<\frac{\pi}{4}\sqrt{1-t_1^2}=\frac{1}{2\pi} \le \max H,
\]
so $t$ is not a point at which the maximum is attained.

Now $D$ is a point where the maximum is attained, so $D$ can neither be less than $t_0$ nor greater than $t_1$, which means $t_0\le D\le t_1$.
Finally, rounding $t_0$ down and $t_1$ up gives $0.1913 \le D \le 0.9793$ (see Figure~\ref{fig:bounds}).
\end{proof}

\section{Open problems}\label{sec:open}
Theorem~\ref{thm:D} gives the bounds $0.1913 \le D \le 0.9793$, but as seen in Figure~\ref{fig:bounds} the gap between the upper and lower bounds for $H$ is large. 

\begin{question}
Is $H$ non-decreasing on $[0,D]$ and non-increasing on $[D,1]$? Is $D$ the only maximiser?
\end{question}

\begin{question}
Find the exact value of $D$. Is $D=2/\pi$, the chord of the semicircular arc of length~$1$?
\end{question}

\begin{question}
Determine $c=\lim_{t\to1}H(t)/\sqrt{1-t}$. By Corollary~\ref{cor:near1},
it must lie between $\sqrt{2}/4$ and $\pi\sqrt{2}/4$, if it exists.
\end{question}

\begin{question}
The current upper bounds for $H$ are rough. Can convex-cover constructions give better upper bounds for $H(t)$ at fixed $t$, in particular near $t=D$?
\end{question}

\subsection*{Use of AI tools}
Originally Claude (Anthropic) chose the problem and developed the definition of $H$ and the proofs.
The author then worked through and verified all proofs, simplified some of them, wrote the text, created the figures, and checked the cited results against the original sources.
Claude commented on the draft and suggested corrections and simplifications.

\end{document}